\documentclass[11pt,reqno]{amsart}
\usepackage[T1]{fontenc}
\usepackage{amsmath,amssymb,amsthm,mathrsfs}
\usepackage[a4paper,margin=26mm,headheight=14pt]{geometry}
\usepackage[hidelinks]{hyperref}
\hypersetup{pdftitle={Classification of complete conformal metrics with prescribed symmetric functions of the negative Ricci tensor on Euclidean space},pdfauthor={Zhenan Sui}}
\allowdisplaybreaks[2]
\numberwithin{equation}{section}
\newtheorem{thm}{Theorem}[section]
\newtheorem{lemma}[thm]{Lemma}
\newtheorem{prop}[thm]{Proposition}
\newtheorem{cor}[thm]{Corollary}
\theoremstyle{definition}
\newtheorem{defn}[thm]{Definition}
\newtheorem{exmp}[thm]{Example}
\theoremstyle{remark}
\newtheorem{rem}[thm]{Remark}
\newcommand{\R}{\mathbb R}
\newcommand{\sph}{\mathbb S^{n-1}}
\newcommand{\Wu}{\mathcal W}
\newcommand{\dd}{\,d}
\newcommand{\eps}{\varepsilon}
\newcommand{\norm}[1]{\lVert#1\rVert}
\DeclareMathOperator{\tr}{tr}
\DeclareMathOperator{\osc}{osc}
\DeclareMathOperator{\Ric}{Ric}

\title[Classification of complete conformal metrics on Euclidean space]
{Classification of complete conformal metrics with prescribed symmetric
functions of the negative Ricci tensor on Euclidean space}
\author{Zhenan Sui}
\address{Institute for Advanced Study in Mathematics of HIT, Harbin Institute of Technology, 150001 Harbin, P. R. China}
\email{suizhenan@126.com}

\author{Zhizhang Wang}
\address{School of Mathematical Sciences, Fudan University, 200433 Shanghai, P. R. China}
\email{zzwang@fudan.edu.cn}

\date{}

\begin{document}
\begin{abstract}
We classify all admissible conformal metrics \(e^{2v}g_{\rm Eucl}\)
on \(\R^n\) for which the \(k\)-th elementary symmetric function
of the eigenvalues of the negative Ricci endomorphism has prescribed
\(k\)-th root comparable to \(|x|^{-\ell}\) at infinity, with \(\ell>2\).
No symmetry of the prescribed function is assumed.
For \(k<n\), each finite limit of \(v\) at infinity determines one
solution, and there is exactly one solution unbounded above.
For \(k=n\), the solutions are parametrized by the limiting slope
\(b=\lim_{|x|\to\infty}v(x)/\log|x|\) in \((0,(\ell-2)/2]\).
The maximal solution in this case has the correction
\(-n^{-1}\log\log|x|\) to the leading logarithmic term.
All the metrics are complete. For radial data every solution is
radial and we obtain a more precise expansion at infinity.
\end{abstract}
\maketitle

\section{Introduction}\label{intro}

Let \(n\ge3\), \(1\le k\le n\), and let \(\psi\) be a smooth positive
function on \(\mathbb R^n\) satisfying
\begin{equation}\label{tail}
 C_0^{-1}|x|^{-\ell}\le\psi(x)\le C_0|x|^{-\ell}
 \quad\text{for } |x|\ge R_0,\qquad \ell>2 .
\end{equation}
For simplicity, write \(\psi \asymp |x|^{- \ell}\).
We want to give a full classification of all positive admissible
solutions of
\begin{equation}\label{eq1-2}
 \sigma_k^{1/k}\big(\lambda(\mathcal W[u])\big)
   =u^{\frac{n+2}{n-2}}\psi(x)\qquad\text{in }\mathbb R^n ,
\end{equation}
where
\begin{equation}\label{eq1-1}
 \mathcal W[u]=(n-2)D^2u+
 \left(\Delta u+\frac{|Du|^2}{u}\right)I-\frac n u\,du\otimes du .
\end{equation}
Here \(Du,D^2u\) and \(\Delta u\) denote the gradient, Hessian and
Laplacian with respect to the Euclidean metric \(g\), respectively.
For a real symmetric \(n\times n\) matrix \(X\), let
\(\lambda(X)=(\lambda_1,\ldots,\lambda_n)\) be its eigenvalues.
The \(k\)-th elementary symmetric function
\[
 \sigma_k(\lambda)=
   \sum_{1\le i_1<\cdots<i_k\le n}\lambda_{i_1}\cdots\lambda_{i_k}
\]
is considered on G{\aa}rding's cone
\[
 \Gamma_k=\{\lambda\in\R^n:\sigma_j(\lambda)>0,\ 1\le j\le k\}.
\]
We write \(X\in\Gamma_k\) for \(\lambda(X)\in\Gamma_k\) and put
\(F(X)=\sigma_k^{1/k}(\lambda(X))\).
Equation \eqref{eq1-2} is elliptic on the admissible class.
We call a positive function \(u\in C^2(\R^n)\) admissible if
\(\mathcal W[u]\in\Gamma_k\) everywhere.

Under the change of variable \(u=e^{mv}\), where \(m=(n-2)/2\),
equation \eqref{eq1-2} is equivalent to
\begin{equation}\label{equiv-form}
 F(W[v])=c_0 e^{2v}\psi(x),\qquad W[v]\in\Gamma_k ,
 \qquad c_0=\frac{2}{(n-2)^2},
\end{equation}
where
\begin{equation}\label{logtensor}
 W[v]=D^2v-dv\otimes dv+
   \left(\frac{\Delta v}{n-2}+|Dv|^2\right)I .
\end{equation}
Indeed \(\mathcal W[u]=c_0^{-1}uW[v]\). The geometric meaning
of the equation follows from the conformal change formula for
\(g_v=e^{2v}g=u^{4/(n-2)}g\),
\[
 \frac{1}{n-2}\Ric_{g_v}
 =\frac{1}{n-2}\Ric_g-D^2v
  -\left(\frac{\Delta v}{n-2}+|Dv|^2\right)g+dv\otimes dv .
\]
Since \(\Ric_g=0\), equation \eqref{equiv-form} takes the form
\begin{equation}\label{geometric-eqn}
 \sigma_k^{1/k}\big(\lambda(-g_v^{-1}\Ric_{g_v})\big)
             =\frac{2}{n-2}\psi .
\end{equation}
We shall see that completeness follows from the equation and \eqref{tail}.

When \(k=1\), taking the trace in \eqref{eq1-1} reduces
\eqref{eq1-2} to
\[
 2(n-1)\Delta u=\psi(x)u^{\frac{n+2}{n-2}} .
\]
The scalar curvature of \(g_v\) is then \(-2\psi/(n-2)\).
The existence of a conformal metric with prescribed scalar curvature
on \(\R^n\) and the related Gaussian curvature problem on \(\R^2\)
were studied by Ni \cite{NiIndiana,NiInvent}. Naito \cite{Naito}
gave an integral construction for bounded positive entire solutions
of semilinear elliptic equations. Cheng and Ni \cite{CN91,CN92}
studied the structure of the full solution sets in these two
curvature problems. In particular, under \eqref{tail} the scalar
curvature problem in dimension \(n\ge3\) admits one solution for
each positive finite limit at infinity and one unbounded maximal
solution \cite{CN92}. It is natural to ask what happens for the fully nonlinear equations.

On compact manifolds with boundary, Guan \cite{Guan08,Guan09}
obtained existence results for complete conformal metrics with
prescribed curvature functions on negative cones. His Dirichlet
theorem and local estimates allow us to pass from global barriers to
solutions on \(\R^n\). Gursky, Streets and Warren
\cite{Gursky-Streets-Warren} also studied the \(\sigma_k\)-Ricci
Dirichlet problem and complete metrics on the interior of a compact
manifold with boundary. For domains in Euclidean space, the related
boundary blow-up problem was investigated in \cite{Sui24}.
In the present problem there is no finite boundary at which to
prescribe values. The behavior at infinity must be deduced from the
equation before it can be used to distinguish solutions.

In \cite{Sui17} the author proved existence of a complete metric
under \eqref{tail} and obtained a maximal admissible solution
\[
 U(x)=\sup\{u(x):u\text{ is a positive admissible solution
 of \eqref{eq1-2} on }\R^n\}.
\]
For \(1\le k<n\), writing \(v_*=m^{-1}\log U\), the estimate is
\(e^{v_*}\asymp |x|^{(\ell-2)/2}\) at infinity. In contrast, for
data comparable to \(|x|^{-\ell}\) with \(\ell\le2\) existence
fails \cite{Sui17}. These existence results leave open the description
of all solutions below the maximal one. The distinction between
\(k<n\) and \(k=n\) can already be seen from a logarithmic test
function. For \(b>0\) and \(x\ne0\),
\begin{equation}\label{logdirection}
 \lambda\big(|x|^2 W[b\log|x|]\big)
   =\big(0,b(b+2),\ldots,b(b+2)\big).
\end{equation}
This vector lies in \(\Gamma_k\) for \(k<n\), but lies on
\(\partial\Gamma_n\). Thus a pure logarithm supplies a nonzero leading
curvature in the former case, whereas for the determinant the next
radial term is decisive. The same distinction arises in the
Ricci--Schouten conversion and the Liouville theorems of
Chu, Li and Li \cite{ChuLiLi2024}, as explained in
Appendix~\ref{app:cone}.

Throughout the paper let
\[
 r=|x|,\qquad a=\frac{\ell-2}{2},\qquad m=\frac{n-2}{2}.
\]
We write \(f\asymp g\) for two-sided comparison by positive constants
and \(f\sim g\) when \(f/g\to1\).

\begin{thm}\label{main-less}
Let \(1\le k<n\) and assume \eqref{tail}. The following solutions
exhaust the positive admissible entire solutions of \eqref{eq1-2}.
\begin{enumerate}
\item For each \(\alpha>0\) there is a unique solution \(u_\alpha\)
such that \(u_\alpha(x)\to\alpha\) as \(r\to\infty\).
\item There is exactly one unbounded solution \(U\). It is the
maximal solution and satisfies
\begin{equation}\label{rate}
 U(x)\asymp r^{ma},\qquad
 v_*(x)=m^{-1}\log U(x)=a\log r+O(1).
\end{equation}
\end{enumerate}
If \(0<\alpha_1<\alpha_2\), then \(u_{\alpha_1}<u_{\alpha_2}<U\).
Moreover \(u_\alpha\uparrow U\) locally uniformly as \(\alpha\to\infty\).
\end{thm}

\begin{thm}\label{main-det}
Let \(k=n\) and assume \eqref{tail}. Every admissible entire
solution of \eqref{equiv-form} is unbounded above. The map
\begin{equation}\label{slope}
 v\longmapsto b=\lim_{|x|\to\infty}\frac{v(x)}{\log |x|}
\end{equation}
is a bijection onto \((0,a]\). For the solution \(v_b\) of slope
\(b\) we have
\begin{align}
 v_b(x)&=b\log r+C_b+o(1) &&(0<b<a),\label{slow}\\
 v_a(x)&=a\log r-\frac1n\log\log r+O(1),\label{endpoint}
\end{align}
where \(C_b\) is determined by \(b\) and the datum. In both cases
\(\osc_{|x|=r}v_b\to0\). The family is strictly increasing in \(b\),
and \(v_b\uparrow v_a\) locally uniformly as \(b\uparrow a\).
In particular, the maximal solution of \eqref{eq1-2} satisfies
\[
 U=e^{m v_a}\asymp r^{ma}(\log r)^{-m/n}.
\]
\end{thm}

Thus all solutions of \eqref{equiv-form} are bounded below. It
follows that \(g_v\) dominates a positive constant multiple of the
Euclidean metric and is complete. For \(k<n\), the bounded solutions
in the \(v\)-variable will be denoted by
\(v_\beta=m^{-1}\log u_{\exp(m\beta)}\), \(\beta\in\R\).

\begin{cor}\label{radial-cor}
Every solution has precisely the orthogonal symmetries of \(\psi\).
In particular, if \(\psi\) is radial, then every solution is radial,
with \(v_r>0\) for \(r>0\). For radial data, \(v(0)\) parametrizes the
entire solutions by the interval \((-\infty,h_*]\), where \(h_*\)
is the value at zero of the maximal solution in the \(v\)-variable.
If \(k=n\), then \(rv_b'(r)\uparrow b\), and for \(0<b<a\),
\begin{equation}\label{radialrate}
 v_b(r)=b\log r+C_b+O(r^{-2n(a-b)}).
\end{equation}
\end{cor}

For general data, the bounded remainder in \eqref{rate} can depend
on the direction even in the limit. We give an example in
Section~\ref{powersection}. If \(r^\ell\psi(r\omega)\) has a uniform
limit, we obtain precise leading constants under the hypotheses
of Proposition~\ref{sharp}. In particular, in the determinant case a
smooth positive limiting function \(P(\omega)\) enters the leading
coefficient through the spherical average of \(P^n\).

\subsection*{Outline of the proof}
We first construct solutions without assuming any asymptotic
information on an arbitrary solution. After the preliminaries in
Section~\ref{prelim}, we construct the finite-limit family in
Section~\ref{bounded-solns} and the unbounded determinant solutions
in Section~\ref{unbounded-solns}. The exterior comparison in
Section~\ref{extsec} proves uniqueness once two solutions are known
to differ by bounded amounts from the same increasing convex function
of \(\log r\). Thus even an unknown additive constant at infinity
does not lead to an extra parameter.

To prove that the list is exhaustive we use two different estimates.
For \(k<n\), in Section~\ref{powersection} a normalized derivative of
\(F\) provides a positive power of \(u\) satisfying a linear elliptic
inequality. Together with subharmonicity of \(u\), this controls
small values on large spheres. At \(k=n\) the power degenerates.
Instead we use the \(n\)-Laplacian and the convexity of the spherical
maximum in \(\log r\) to obtain the limiting slope and vanishing
angular oscillation in Section~\ref{detsec}. Section~\ref{radialsec}
gives the radial initial value description, and
Section~\ref{sharpsec} treats the leading asymptotic constants.
The appendix gives a second proof of radiality for bounded solutions
under an exact power tail and radial data.

\section{Preliminaries}\label{prelim}

\vspace{2mm}

\subsection{Subsolutions, supersolutions and comparison}~

\vspace{2mm}

We use the standard facts that the matrix cone \(\Gamma_k\) is
convex and stable under addition of positive semidefinite matrices,
and that \(F\) is elliptic, concave and homogeneous of degree one
on this cone, with continuous extension zero on its boundary
\cite{CNS}.

\begin{defn}
A positive function \(\underline u\in C^2(\Omega)\) is a subsolution
of \eqref{eq1-2} if at every point of \(\Omega\)
\[
 \Wu[\underline u]\in\Gamma_k,\qquad
 F(\Wu[\underline u])\ge \underline u^{(n+2)/(n-2)}\psi(x).
\]
A positive function \(\overline u\in C^2(\Omega)\) is a supersolution
if at every point either \(\Wu[\overline u]\notin\Gamma_k\) or
\[
 F(\Wu[\overline u])\le\overline u^{(n+2)/(n-2)}\psi(x).
\]
The corresponding definitions for \eqref{equiv-form} are obtained
by taking \(v=m^{-1}\log u\).
\end{defn}

\begin{prop}\label{Prop0-1}
If \(u\) is a subsolution, then \(cu\) is a subsolution for
\(0<c<1\). If \(u\) is a supersolution, then \(cu\) is a
supersolution for \(c>1\). If \(\Wu[u]\notin\Gamma_k\) everywhere,
then \(cu\) is a supersolution for every \(c>0\).
\end{prop}
\begin{proof}
This follows from \(\Wu[cu]=c\Wu[u]\) and \((n+2)/(n-2)>1\).
Equivalently, subtracting a positive constant from a subsolution
of \eqref{equiv-form}, or adding one to a supersolution, preserves
the corresponding inequality.
\end{proof}

The following comparison principle is used throughout the paper
(cf. \cite{Gursky-Streets-Warren,Sui24}).
\begin{prop}\label{compare}
Let \(\Omega\subset\R^n\) be bounded. If \(\underline u,\overline u\)
are a subsolution and a supersolution of \eqref{eq1-2}, respectively,
continuous and positive on \(\overline\Omega\), and
\(\underline u\le\overline u\) on \(\partial\Omega\), then
\(\underline u\le\overline u\) in \(\Omega\).
The same conclusion holds for \eqref{equiv-form}.
\end{prop}
\begin{proof}
At a positive interior maximum of \(\underline v-\overline v\),
the gradients agree and \(W[\underline v]\le W[\overline v]\).
This forces \(W[\overline v]\in\Gamma_k\), and hence
\[
 c_0\psi e^{2\underline v}\le F(W[\underline v])
 \le F(W[\overline v])\le c_0\psi e^{2\overline v},
\]
a contradiction.
\end{proof}

\begin{cor}\label{at-infinity}
If \(\psi_1\le\psi_2\), and \(v_i\) are entire admissible solutions
for \(\psi_i\) satisfying
\(\limsup_{|x|\to\infty}(v_2-v_1)\le0\), then \(v_2\le v_1\)
throughout \(\R^n\). In particular a prescribed positive finite
limit of \(u\) at infinity determines at most one solution.
\end{cor}
\begin{proof}
The function \(v_2\) is a subsolution for \(\psi_1\).
Compare it with \(v_1+\eps\) on all sufficiently large balls and
let \(\eps\downarrow0\).
\end{proof}

\begin{prop}\label{strict-alt}
If \(v_1\le v_2\) solve \eqref{equiv-form} for the same \(\psi\),
then \(v_1\equiv v_2\) or \(v_1<v_2\) everywhere.
\end{prop}
\begin{proof}
In the spirit of the comparison results of Cheng and Ni \cite{CN92}, it is
enough to apply the strong maximum principle to the difference.
For completeness let \(w=v_2-v_1\) and put
\[
 P^{ij}=\int_0^1 F^{ij}\big((1-s)W[v_1]+sW[v_2]\big)\dd s,
 \qquad F^{ij}(X)=\frac{\partial F}{\partial X_{ij}}(X).
\]
Linearizing along this matrix segment gives
\begin{equation}\label{linearized-eqn}
 \sum A^{ij}w_{ij}+\sum B^i w_i+Cw=0 ,
\end{equation}
where, writing \(z=v_1+v_2\),
\begin{align*}
 A^{ij}&=P^{ij}+\frac{\tr P}{n-2}\delta_{ij},\\
 B^i&=(\tr P)z_i-\sum_j P^{ij}z_j,\qquad
 C=-2c_0\psi\int_0^1e^{2((1-s)v_1+sv_2)}\dd s .
\end{align*}
On every fixed ball the coefficient matrix is uniformly elliptic,
the coefficients are bounded and \(C<0\). The result follows.
\end{proof}

\vspace{2mm}

\subsection{Existence by exhaustion}~

\vspace{2mm}

\begin{prop}\label{exhaustion}
Between any ordered smooth entire subsolution and supersolution of
\eqref{equiv-form} there exists a smooth admissible entire solution.
The analogous statement holds in the positive variable. A locally
uniformly bounded family of smooth solutions in the \(v\)-variable
for a fixed \(\psi\) is precompact in \(C^2_{\rm loc}\).
\end{prop}
\begin{proof}
On a ball \(B_R\), a smooth admissible solution with any smooth boundary value exists by
Guan \cite[Corollary 5.4]{Guan08}. Here the background tensor is zero,
the trace coefficient is \(1/(n-2)>0\), and the right side
\(c_0\psi(x)e^{2z}\) is positive, tends to zero as \(z\to-\infty\)
and to infinity as \(z\to+\infty\), uniformly on the closed ball.
An admissible function on the closed ball is \(x\mapsto |x|^2\),
since its Hessian contribution is positive definite and its gradient
contribution is positive semidefinite.

Solve on \(B_j(0)\) with the lower barrier as boundary value and
use Proposition~\ref{compare}. On any fixed compact set the two
barriers give bounds on \(v\) independent of large \(j\).
The first and second derivative estimates of
\cite[Theorems 2.1 and 3.1]{Guan08} then apply on smaller balls.
The bound on \(W[v]\) and the positive local lower bound on \(F(W[v])\)
keep the matrices in a compact subset of \(\Gamma_k\). Indeed,
the Newton--Maclaurin inequalities bound all lower symmetric
functions away from zero. Concavity and local uniform ellipticity
then give interior Evans--Krylov estimates \cite{Evans,Krylov} and smooth compactness
by bootstrapping. A diagonal subsequence gives the asserted solution.
The same compactness applies to locally bounded families of smooth
solutions with the fixed datum. See also the exhaustion argument
in \cite[Section 2]{Sui17}. These local estimates require bounds on derivatives of the datum
on fixed compact sets only.
\end{proof}

\vspace{2mm}

\subsection{An upper bound and the radial eigenvalues}~

\vspace{2mm}

For \(B_s(x_0)\) put \(\rho=|x-x_0|\) and
\[
 b(x)=\log\frac{K s}{s^2-\rho^2},\qquad
 K^2=\frac{4(n-1)\binom nk^{1/k}}{(n-2)c_0\inf_{B_s(x_0)}\psi}.
\]
Since \(W[b]=\frac{4(n-1)}{n-2}\frac{s^2}{(s^2-\rho^2)^2}I\),
this is an upper barrier tending to infinity at the boundary.
Comparison on slightly smaller balls gives \(e^{v(x_0)}\le K/s\)
whenever the solution is defined on a neighborhood of the closed ball.
Taking \(s=|x_0|/2\) for large \(|x_0|\), and \(s=1\) on compact sets,
we obtain for all entire solutions
\begin{equation}\label{upper}
 e^{v(x)}\le C(1+|x|)^a,\qquad u(x)\le C(1+|x|)^{ma}.
\end{equation}
Here and below \(C\) may change from line to line. Finally,
\begin{equation}\label{subharm}
 0<\tr W[v]=\frac{2(n-1)}{n-2}
             \big(\Delta v+m|Dv|^2\big)
       =\frac{2(n-1)}{m(n-2)}\,\frac{\Delta u}{u}.
\end{equation}
In particular \(u\) is strictly subharmonic.

For a function \(g=g(t)\), \(t=\log r\), put \(p=g'\), \(q=g''\).
The eigenvalues of \(r^2 W[g]\) are
\begin{equation}\label{radial}
 \frac{n-1}{n-2}q,\qquad p(p+2)+\frac{q}{n-2}
       \quad\text{(the latter repeated \(n-1\) times)} .
\end{equation}
We use these functions for comparison with arbitrary solutions.

\section{Bounded solutions when $k<n$}\label{bounded-solns}

In this section we construct a positive admissible solution with
prescribed finite limit at infinity. We use radial barriers throughout
the construction, allowing $\psi$ to depend on all the variables.

\begin{thm}\label{bounded-existence}
Let $1\le k<n$ and suppose that $\psi$ satisfies \eqref{tail}.
For every $\alpha>0$ there exists a unique positive admissible solution
$u_\alpha$ of \eqref{eq1-2} on $\mathbb R^n$ such that
\[
 u_\alpha(x)\longrightarrow\alpha\qquad\text{as }|x|\to\infty.
\]
\end{thm}

\subsection*{A change of dependent variable}
Let $u(x)=u(|x|)=u(r)$ be a positive radially symmetric function.
By direct calculation,
\[
 u_i=\frac{x_i}{r}u',\qquad
 u_{ij}=\frac{x_i x_j}{r^2}u''
   +\left(\frac{\delta_{ij}}{r}-\frac{x_i x_j}{r^3}\right)u',
 \qquad \Delta u=u''+\frac{n-1}{r}u'.
\]
Thus the tangential and radial eigenvalues of $\mathcal W[u]$ are,
respectively,
\begin{align}
 T&=u''+(2n-3)\frac{u'}r+\frac{(u')^2}{u}
       &&\text{of multiplicity }n-1,\label{eq4-7-1}\\
 S&=(n-1)\left(u''+\frac{u'}r-\frac{(u')^2}{u}\right)
       &&\text{of multiplicity }1.\label{eq4-7-2}
\end{align}
Writing $D=n+k(n-2)$ and $N=2n^2-nk-3n+2k$, we obtain
\begin{equation}\label{eq2-1}
\begin{aligned}
 \sigma_k(\mathcal W[u])
 &=\frac1n\binom nk T^{k-1}\big((n-k)T+kS\big)\\
 &=\frac1n\binom nk T^{k-1}
 \left(Du''+N\frac{u'}r-n(k-1)\frac{(u')^2}{u}\right).
\end{aligned}
\end{equation}
Letting $u=w^p$ with
\[
 p=\frac{D}{2(n-k)}\ge1,
\]
we eliminate the quadratic term in the last factor of \eqref{eq2-1}.
In fact, if
\[
 A=\frac ND,\qquad
 q=1+\frac{4p}{n-2}=\frac{n^2+kn-2k}{(n-k)(n-2)},\qquad
 c=\frac4p\left(\frac{n}{D\binom nk}\right)^{1/k},
\]
and
\[
 L_Aw=w''+A\frac{w'}r,\qquad
 B[w]=w''+(2n-3)\frac{w'}r+
       \frac{k(n-1)}{n-k}\frac{(w')^2}{w},
\]
then $T=pw^{p-1}B[w]$ and $(n-k)T+kS=pw^{p-1}D L_Aw$.
Consequently the radial expression for \eqref{eq1-2} is
\begin{equation}\label{eq2-2}
 B[w]^{k-1}L_Aw=\left(\frac c4\right)^k\psi(x)^k w^{kq}.
\end{equation}
For a radial subsolution the corresponding inequality must hold at
every point of the sphere of radius $r$.

Since $1<A<2n-3$, we have $B[w]\ge L_Aw$ if $w>0$ and $w'\ge0$.
It follows that, to construct an admissible subsolution $u=w^p$,
it suffices to require
\begin{equation}\label{radial-sufficient}
 w>0,\qquad w'\ge0,\qquad L_Aw\ge\frac c4\psi(x)w^q.
\end{equation}
Indeed, in this case $T>0$ and $(n-k)T+kS>0$. For $1\le j\le k$,
\[
 (n-j)T+jS=\left(1-\frac jk\right)nT
                  +\frac jk\big((n-k)T+kS\big)>0.
\]
Formula \eqref{eq2-1} with $j$ in place of $k$ gives the required
admissibility. At the origin the quotients $w'/r$ and $u'/r$ are
understood by continuity.

\subsection*{A smooth maximum}
We recall the following elementary smoothing lemma
(see Guan \cite{GuanP02}), which will also be used in the next section.
\begin{lemma}\label{smooth-max}
For every $\epsilon>0$ there is an even function
$h_\epsilon\in C^\infty(\mathbb R)$ such that
\[
 |s|\le h_\epsilon(s)\le |s|+\epsilon,\qquad
 h_\epsilon(s)=|s|\quad\text{if } |s|\ge\epsilon,
\]
and
\[
 |h_\epsilon'|\le1,\qquad h_\epsilon''\ge0,\qquad
 h_\epsilon'(s)\ge0\quad\text{if }s\ge0.
\]
\end{lemma}
\begin{proof}
Convolve $|s|$ with a nonnegative even smooth mollifier of integral
one supported in $(-\epsilon,\epsilon)$. The stated bounds follow
from convexity and the Lipschitz property of the absolute value.
\end{proof}

\begin{proof}[Proof of Theorem~\ref{bounded-existence}]
By \eqref{tail} we may choose a smooth positive radial majorant
$\psi_1(r)=C_1(1+r^2)^{-\ell/2}$ of $\psi(x)$. In particular,
$\int_0^\infty s\psi_1(s)\,ds<\infty$. Put $\gamma=\alpha^{1/p}$
and consider
\begin{equation}\label{eq2-3}
 w_1''+A\frac{w_1'}r=c\psi_1(r)\gamma^q,\qquad
 w_1'(0)=0,\qquad w_1(\infty)=\gamma.
\end{equation}
Multiplying by $r^A$ and integrating twice yields
\begin{align*}
 w_1'(r)&=c\gamma^q r^{-A}\int_0^r\psi_1(s)s^A\,ds,\\
 w_1(r)&=\gamma-c\gamma^q\int_r^\infty
                  t^{-A}\int_0^t\psi_1(s)s^A\,ds\,dt .
\end{align*}
Following the idea of Naito \cite{Naito}, we change the order
of integration to obtain
\begin{equation}\label{eq2-9}
\begin{aligned}
 w_1(r)
 &=\gamma-\frac{c\gamma^q}{A-1}
    \left(r^{1-A}\int_0^r\psi_1(s)s^A\,ds
              +\int_r^\infty\psi_1(s)s\,ds\right)\\
 &=\gamma-c\gamma^q r^{1-A}\int_0^r
           t^{A-2}\int_t^\infty\psi_1(s)s\,ds\,dt .
\end{aligned}
\end{equation}
Thus $w_1$ is well defined, strictly increasing for $r>0$, and
tends to $\gamma$ at infinity. It is smooth as a function of $x$
at zero, as is seen from
$w_1'(r)=c\gamma^q r\int_0^1\psi_1(rt)t^A\,dt$.
In particular,
\[
 w_1(0)=\gamma-\frac{c\gamma^q}{A-1}\int_0^\infty s\psi_1(s)\,ds .
\]

\smallskip
\noindent\emph{Case (i).} If $w_1(0)>0$, then
$L_A w_1=c\psi_1\gamma^q\ge c\psi w_1^q$ everywhere.
By \eqref{radial-sufficient}, $\underline u=w_1^p$ is an admissible
subsolution of \eqref{eq1-2}.

\smallskip
\noindent\emph{Case (ii).} Suppose $w_1(0)\le0$. Choose $r_0>0$
such that $w_1(r_0)>0$. For $r\le r_0<R$ consider
\[
 u_2(r)=(R^2-r^2)^{1-n/2}.
\]
Direct calculation gives
\[
 \mathcal W[u_2]=2(n-1)(n-2)R^2 (R^2-r^2)^{-n/2-1}I.
\]
Set $w_2=u_2^{1/p}=(R^2-r^2)^{-\lambda}$, where
\[
 \lambda=\frac{(n-2)(n-k)}{D}=\frac{A-1}{2},\qquad
 \lambda(q-1)=2 .
\]
Since $w_2'=2\lambda r(R^2-r^2)^{-\lambda-1}$, we obtain
\begin{equation}\label{eq2-8}
\begin{aligned}
 L_Aw_2
 &=2\lambda(1+A)(R^2-r^2)^{-\lambda-1}
     +4\lambda(\lambda+1)r^2(R^2-r^2)^{-\lambda-2}\\
 &=4\lambda(\lambda+1)R^2 w_2^q.
\end{aligned}
\end{equation}
Now choose $R$ sufficiently large that
\[
 4\lambda(\lambda+1)R^2\ge c\sup_{|x|\le r_0}\psi(x),
 \qquad w_2(r_0)<w_1(r_0).
\]
Then $L_A w_2\ge c\psi w_2^q$ on $[0,r_0]$.

Write $M(r)=\max\{w_1(r),w_2(r)\}$ on $[0,r_0]$.
Since $0<M(r)<\gamma$ there, we can choose $\epsilon>0$
sufficiently small that
\[
 w_2(0)-w_1(0)>2\epsilon,\qquad w_1(r_0)-w_2(r_0)>2\epsilon,
\]
and
\begin{equation}\label{eq2-10}
 M+\epsilon<\gamma,\qquad (M+\epsilon)^q\le2M^q
                  \quad\text{on }[0,r_0].
\end{equation}
Let $h=h_\epsilon$ be as in Lemma~\ref{smooth-max} and define
\[
 \underline w(r)=
 \begin{cases}
 \tfrac12\big(w_1+w_2+h(w_1-w_2)\big),&0\le r\le r_0,\\
 w_1(r),&r\ge r_0 .
 \end{cases}
\]
This function agrees with $w_2$ near zero and with $w_1$ near
$r_0$. It is smooth and satisfies $M\le\underline w\le M+\epsilon$
on $[0,r_0]$. On this interval, with $h'$ and $h''$ evaluated at
$w_1-w_2$, we have
\begin{align*}
 \underline w'&=\frac{1+h'}2 w_1'+\frac{1-h'}2 w_2'\ge0,\\
 L_A\underline w
 &=\frac{h''}2(w_1'-w_2')^2
       +\frac{1+h'}2 L_Aw_1+\frac{1-h'}2 L_Aw_2 .
\end{align*}
Both $L_A w_i$ are positive. The coefficient of $L_A w_i$
is at least $1/2$ whenever $w_i=M$. Hence \eqref{eq2-3},
\eqref{eq2-8} and \eqref{eq2-10} imply
\[
 L_A\underline w\ge\frac c2\psi(x)M^q
                 \ge\frac c4\psi(x)\underline w^q .
\]
For $r\ge r_0$ the same inequality follows from \eqref{eq2-3}.
Thus $\underline u=\underline w^p$ is a positive admissible
subsolution by \eqref{radial-sufficient}.

In both cases $\underline u$ is smooth, strictly increasing for
$r>0$, and tends to $\alpha$ at infinity. The constant
$\overline u=\alpha$ is an upper barrier since
$\mathcal W[\overline u]=0$. Applying Proposition~\ref{exhaustion}
in the variable $v=m^{-1}\log u$ gives an admissible solution
$\underline u\le u_\alpha\le\alpha$, which has the prescribed limit.
If $\tilde u$ is another such solution, then
$u_\alpha\le(1+\epsilon)\tilde u$ on all sufficiently large spheres.
By Proposition~\ref{compare}, the same inequality
holds on the enclosed balls. Letting $\epsilon\downarrow0$ gives
$u_\alpha\le\tilde u$.
Interchanging the two solutions proves uniqueness.
\end{proof}

\section{Infinitely many unbounded solutions when $k=n$}\label{unbounded-solns}

In this section we consider
\begin{equation}\label{eq4-1}
 (\det W[v])^{1/n}=c_0 e^{2v}\psi(x),\qquad W[v]>0.
\end{equation}
We construct radially symmetric subsolutions and supersolutions.
The function \(\psi\) need not be radially symmetric.

\begin{prop}\label{det-existence}
Assume \eqref{tail} and let \(a=(\ell-2)/2\).
For every \(0<b<a\) there exists an entire admissible solution
of \eqref{eq4-1} such that
\[
 e^{v(x)}\asymp |x|^b\qquad\text{as }|x|\to\infty .
\]
There is also an entire admissible solution satisfying
\[
 e^{v(x)}\asymp |x|^a(\log|x|)^{-1/n}
 \qquad\text{as }|x|\to\infty .
\]
\end{prop}

\begin{proof}
For a radial function \(f=f(r)\), put
\[
 A[f]=f''+\frac{f'}r,\qquad
 B[f]=f''+(2n-3)\frac{f'}r+(n-2)(f')^2 .
\]
The radial and tangential eigenvalues of \(W[f]\) are
\((n-1)A[f]/(n-2)\) and \(B[f]/(n-2)\), respectively. Hence
\begin{equation}\label{det-radial}
 \det W[f]=\frac{n-1}{(n-2)^n}A[f]B[f]^{n-1}.
\end{equation}
Note that \(B[f]\ge A[f]\) whenever \(f'\ge0\).

\smallskip
\noindent\emph{The exterior function for \(0<b<a\).}
Let
\[
 v(r)=\beta\log(1+r^s)+C,\qquad 0<s<n(\ell-2),
\]
where \(\beta>0\) and \(C\in\mathbb R\) are constants to be determined.
By direct computation,
\[
 v'=\frac{\beta s r^{s-1}}{1+r^s},\qquad
 v''=\frac{\beta s r^{s-2}(s-1-r^s)}{(1+r^s)^2}.
\]
It follows that
\begin{align*}
 A[v]&=\frac{\beta s^2 r^{s-2}}{(1+r^s)^2},\\
 B[v]&=\frac{\beta s r^{s-2}}{(1+r^s)^2}
       \big(2n+s-4+(n-2)(2+\beta s)r^s\big).
\end{align*}
In particular \(W[v]>0\) for \(r>0\), and as \(r\to\infty\),
\[
 (\det W[v])^{1/n}\asymp r^{-s/n-2},\qquad
 c_0 e^{2v}\psi(x)\asymp r^{2\beta s-\ell}.
\]
Equating the powers, we choose
\begin{equation}\label{det-exponents}
 \beta=\frac{\ell-2}{2s}-\frac1{2n},\qquad
 b=\beta s=a-\frac{s}{2n}.
\end{equation}
Thus each \(b\in(0,a)\) is obtained by taking \(s=2n(a-b)\).

\smallskip
\noindent\emph{The interior function.}
Since \(v\) may fail to be smooth or admissible at zero, we consider
\[
 w(r)=c-\log(R^2-r^2),\qquad 0\le r\le1<R .
\]
We have
\[
 w'=\frac{2r}{R^2-r^2},\qquad
 w''=\frac{2(R^2+r^2)}{(R^2-r^2)^2},
\]
and consequently
\[
 A[w]=\frac{4R^2}{(R^2-r^2)^2},\qquad
 B[w]=\frac{4(n-1)R^2}{(R^2-r^2)^2}.
\]
To construct a subsolution we require
\(v(1/2)<w(0)\) and \(w(1)<v(1)\), or equivalently
\begin{equation}\label{Condition_1}
 2\log R+\beta\log(1+2^{-s})<c-C
 <\beta\log 2+\log(R^2-1).
\end{equation}
This interval is nonempty for \(R=R_*\) sufficiently large.
Choose \(c_*-C_*\) in the interval and denote the corresponding
functions by \(v_{-},w_{-}\).

For the supersolution we require \(w(1/2)<v(0)\) and \(v(1)<w(1)\).
Combining these conditions gives
\begin{equation}\label{Condition_2}
 \beta\log 2+\log(R^2-1)<c-C<\log(R^2-1/4).
\end{equation}
Choose \(R=R^*>1\) sufficiently close to one, and then choose
\(c^*-C^*\) in this interval. Denote the resulting functions by
\(v_{+},w_{+}\). So far only the differences of the two pairs of
constants have been prescribed.

\smallskip
\noindent\emph{The smooth subsolution and supersolution.}
Let \(h_\epsilon\) be as in Lemma~\ref{smooth-max}. Choose
\(\epsilon>0\) sufficiently small that
\begin{align*}
 w_{-}-v_{-} &>2\epsilon,\qquad v_{+}-w_{+}>2\epsilon
                       &&(0\le r\le1/2),\\
 v_{-}(1)-w_{-}(1)&>2\epsilon,\qquad w_{+}(1)-v_{+}(1)>2\epsilon .
\end{align*}
This is possible by \eqref{Condition_1}, \eqref{Condition_2} and
monotonicity. On \(0\le r\le1\) set
\begin{align*}
 \underline v&=\tfrac12\big(v_{-}+w_{-}+h_\epsilon(v_{-}-w_{-})\big),\\
 \overline v&=\tfrac12\big(v_{+}+w_{+}-h_\epsilon(v_{+}-w_{+})\big).
\end{align*}
For \(r\ge1\) set \(\underline v=v_{-}\) and \(\overline v=v_{+}\).
These functions are smooth, since they coincide with the interior
functions on \(r\le1/2\) and with the exterior functions near \(r=1\).
On the unit ball we have
\begin{align*}
 \max\{v_{-},w_{-}\}&\le\underline v\le\max\{v_{-},w_{-}\}+\epsilon/2,\\
 \min\{v_{+},w_{+}\}-\epsilon/2&\le\overline v\le\min\{v_{+},w_{+}\}.
\end{align*}

For \(f=\tfrac12(v+w\pm h_\epsilon(v-w))\) on \(1/2<r<1\),
write \(\theta=(1\pm h_\epsilon'(v-w))/2\in[0,1]\).
Direct calculation shows that
\[
 f'=\theta v'+(1-\theta)w',\qquad
 f''=\theta v''+(1-\theta)w''
       \pm\tfrac12 h_\epsilon''(v-w)(v'-w')^2.
\]
Both functions are strictly increasing for \(r>0\). For the plus
sign this gives
\[
 B[\underline v]\ge A[\underline v]\ge
 \theta A[v_{-}]+(1-\theta)A[w_{-}]>0.
\]
Hence \(\underline v\) is admissible everywhere. For the minus sign,
using the convexity of the square, we obtain
\[
 B[\overline v]\le\theta B[v_{+}]+(1-\theta)B[w_{+}].
\]
Where \(W[\overline v]>0\), the inequality
\(A[\overline v]\le B[\overline v]\) gives
\[
 (\det W[\overline v])^{1/n}\le
 \frac{(n-1)^{1/n}}{n-2}B[\overline v].
\]

We now fix the additive constants. By compactness on the unit ball
and the matching of powers in \eqref{det-exponents},
\[
 \inf_{\mathbb R^n}
 \frac{(\det W[\underline v])^{1/n}}{c_0 e^{2\underline v}\psi}>0,
 \qquad
 \sup_{\{W[\overline v]>0\}}
 \frac{(\det W[\overline v])^{1/n}}{c_0 e^{2\overline v}\psi}<\infty .
\]
Subtracting the same large constant from \(c_*,C_*\) decreases
\(\underline v\) by that constant without changing its tensor.
Similarly we increase \(c^*,C^*\) by a common large constant.
We thus obtain a subsolution and a supersolution of \eqref{eq4-1}.
They can be chosen strictly ordered on the whole space, since their
difference is constant for \(r\ge1\) and bounded on \(r\le1\).
By Proposition~\ref{exhaustion} there exists an admissible solution
between them. Both barriers equal \(b\log r+O(1)\) at infinity.
This proves the assertion for \(0<b<a\).

\smallskip
\noindent\emph{The critical case \(b=a\).}
For a radial function \(f(r)\), let \(t=\log r\),
\(p=d f(e^t)/dt\) and \(q=dp/dt\). Formula \eqref{det-radial}
becomes
\begin{equation}\label{det-cylinder}
 r^{2n}\det W[f]=\frac{n-1}{n-2}\,q
       \left(p(p+2)+\frac{q}{n-2}\right)^{n-1}.
\end{equation}
Choose \(0<\rho<na\) and put
\[
 z=\tfrac12\log(1+r^2),\qquad G(r)=az-\tfrac1n\log(1+\rho z).
\]
As a function of \(z\), \(G\) is strictly increasing and strictly
convex. Since \(dz/dt=r^2/(1+r^2)\) and
\(d^2z/dt^2=2r^2/(1+r^2)^2\), both \(p,q\) are positive for
\(r>0\). Moreover \(D^2G(0)=(a-\rho/n)I>0\), so \(G\) is
smooth and admissible on \(\mathbb R^n\). As \(t\to\infty\),
\[
 G(e^t)=at-\tfrac1n\log t+O(1),\qquad
 p\longrightarrow a,\qquad t^2q\longrightarrow 1/n .
\]
It follows from \eqref{det-cylinder} and \eqref{tail} that
\[
 (\det W[G])^{1/n}\asymp r^{-2}(\log r)^{-2/n}
       \asymp c_0 e^{2G}\psi(x)
       \qquad\text{as }r\to\infty .
\]
By positivity and compactness the quotient of the first and last
expressions is bounded above and away from zero on all of
\(\mathbb R^n\). Thus \(G-C\) and \(G+C\) are ordered lower and
upper solutions for large \(C>0\). Another application of
Proposition~\ref{exhaustion} proves the critical case.
\end{proof}

For later use, the exterior functions in this construction are
\begin{equation}\label{det-profile}
 H_b(t)=
 \begin{cases}
  \beta\log(1+e^{st}), & 0<b<a,\quad s=2n(a-b),\quad\beta=b/s,\\
  G(e^t), & b=a .
 \end{cases}
\end{equation}
In either case \(H_b'(t)\to b\), \(H_b''(t)>0\), and for \(r=e^t\)
large the quotient of \((\det W[H_b(\log r)])^{1/n}\) by
\(c_0 e^{2H_b(t)}\psi(x)\) is bounded above and away from zero.

\section{Uniqueness in an unbounded growth class}\label{extsec}

Comparison at infinity in Corollary~\ref{at-infinity} requires
one-sided control of a difference in the limit. For the solutions in
Section~\ref{unbounded-solns} we initially know only its boundedness.
To overcome this difficulty, we add a small multiple of \(\log r\)
to one solution together with a concave function of its bounded
remainder. The concavity compensates for the change in the quadratic
gradient terms. This argument applies to all \(1\le k\le n\).

\begin{lemma}\label{unified}
Suppose \(v,w\) solve \eqref{equiv-form} for the same datum and for
\(t=\log |x|\ge T>0\) satisfy
\[
 v(x)=g(t)+O(1),\qquad w(x)=g(t)+O(1),
 \qquad 0<p_0\le g'(t)\le p_1,\qquad g''(t)\ge0
\]
for a \(C^2\) function \(g\). Then \(w=v\).
\end{lemma}

\begin{proof}
It suffices to prove \(w\le v\). For a symmetric matrix \(X\)
and vectors \(\xi,\zeta\), put
\[
 \mathcal P(X)=X+\frac{\tr X}{n-2}I,\qquad
 Q(\xi)=|\xi|^2I-\xi\otimes\xi,\quad
 Q(\xi,\zeta)=\tfrac12\big(Q(\xi+\zeta)-Q(\xi)-Q(\zeta)\big).
\]
Thus \(W[v]=\mathcal P(D^2v)+Q(Dv)\).
In the exterior let \(h=v-g(t)\), \(z=Dt\), \(\xi=Dh\), \(p=g'(t)\).
Direct differentiation gives
\[
 \mathcal P(D^2t)=2Q(z),\qquad
 W[g]=g''\mathcal P(z\otimes z)+p(p+2)Q(z)
        \ge p_0(p_0+2)Q(z).
\]
Choose \(K\ge1\) so large that
\(Kp_0(p_0+2)>3+2p_1+4/K\).
On the bounded range of \(h\) choose a smooth function \(\Phi\)
satisfying
\[
 \Phi'\ge K,\qquad \Phi''=-4(n-2)\Phi',\qquad 2\Phi\ge\Phi' .
\]
For example, take \(A-B\exp(-4(n-2)h)\) with \(B\) large and
then \(A\) large. For sufficiently small \(\eps>0\) set
\[
 V=v+\eps\big(t+\Phi(h)\big),\qquad d=\eps\Phi'(h),
 \qquad K\eps\le d\le1 .
\]
The following matrix comparison does not involve the derivatives
of \(\psi\). Using \(DV=(p+\eps)z+(1+d)\xi\) gives
\begin{align*}
 W[V]-(1+d)W[v]
  ={}&-d W[g]+\eps(2+2p+\eps)Q(z)\\
    &+\eps\Phi''(h)\mathcal P(\xi\otimes\xi)+d(1+d)Q(\xi)\\
    &+2\eps(1+d)Q(\xi,z).
\end{align*}
Since \(Q\) is positive semidefinite as a quadratic form in its
argument, completing the square gives
\[
 2\eps(1+d)Q(\xi,z)
 \le dQ(\xi)+\frac{\eps^2(1+d)^2}{d}Q(z).
\]
The term involving \(\Phi''\) is at most \(-4d|\xi|^2I\), which
absorbs the terms in \(Q(\xi)\). The remaining coefficient of
\(Q(z)\) is at most \(\eps(3+2p_1+4/K)-dp_0(p_0+2)\le0\).
Thus
\begin{equation}\label{matrixbar}
 W[V]\le(1+d)W[v],\qquad 1+d\le e^{2(V-v)} .
\end{equation}
At any point where \(W[V]\in\Gamma_k\), monotonicity and homogeneity
therefore give \(F(W[V])\le c_0\psi e^{2V}\).
At a positive interior maximum of \(w-V-c\), \(c\ge0\),
one would have \(W[w]\le W[V]\), which itself forces
\(W[V]\in\Gamma_k\). Hence such a maximum is impossible even though
we did not assume admissibility of the perturbed function.

Set \(c=\max(0,\max_{|x|=e^T}(w-v))\). We have \(w\le V+c\)
on the inner sphere and near infinity, since \(w-v\) is bounded
and \(V-v\to+\infty\). Comparison on annuli and then
\(\eps\downarrow0\) show \(w-v\le c\) throughout the exterior.
The same bound holds on the inner ball by comparison with \(v+c\).
If \(c>0\), the difference attains a positive global maximum on the
inner sphere, contradicting the equation there. Thus \(c=0\).
Reversing the roles of \(v,w\) proves the lemma.
\end{proof}

\begin{cor}\label{comparison-data}
Suppose \(\psi_1\le\psi_2\), and \(v_i\) solves \eqref{equiv-form}
with datum \(\psi_i\). If both have bounded difference from the
same \(g\) as in Lemma~\ref{unified}, then \(v_2\le v_1\).
\end{cor}
\begin{proof}
In the first half of the proof take \(v=v_1\) and \(w=v_2\).
Every comparison still holds since \(w\) is a subsolution for
\(\psi_1\).
\end{proof}

\section{Classification when $1\le k<n$}\label{powersection}

Throughout this section \(1\le k<n\). For symmetric matrices let \(B:X=\tr(BX)\) and
\(B[\xi,\xi]=\xi^TB\xi\). The following estimate is where a strict
gap between \(k\) and \(n\) is essential for the argument on spheres.

\begin{lemma}\label{newton}
For \(X\in\Gamma_k\), put \(T=\tr DF(X)\) and \(P=DF(X)/T\).
Then
\begin{equation}\label{matrix}
 T\ge\binom nk^{1/k},\qquad 0<P\le\frac{k}{n}I,\qquad\tr P=1 .
\end{equation}
\end{lemma}

\begin{proof}
Concavity and homogeneity give \(DF(X):Y\ge F(Y)\) on
\(\overline{\Gamma}_k\). Taking \(Y=I\) proves the lower bound for
\(T\). For every unit vector \(e\), the matrix
\(Y=I-(n/k)e\otimes e\) belongs to \(\overline{\Gamma}_k\),
since \(\sigma_j(Y)=\binom nj(1-j/k)\) for \(1\le j\le k\),
and replacing \(n/k\) by any slightly smaller number gives a
point of \(\Gamma_k\). Hence \(0\le DF(X):Y=T-(n/k)DF(X)[e,e]\).
Ellipticity gives the remaining assertions.
\end{proof}

Apply the lemma at \(X=W[v]\) and put \(B=P+I/(n-2)\).
Euler's identity for \(F\) gives the exact equality
\[
 B:D^2v+(I-P)[Dv,Dv]=c_0\psi e^{2v}/T.
\]
With \(A=1/(n-2)\), this implies
\[
 \lambda_0 I\le B\le\Lambda_0 I,\qquad
 I-P\ge\delta B,\qquad
 \lambda_0=A,\quad\Lambda_0=A+k/n,\quad
 \delta=\frac{1-k/n}{A+k/n}>0 .
\]
Consequently \(w=e^{\delta v}=u^\theta\), \(\theta=\delta/m>0\),
satisfies
\begin{equation}\label{pw}
 B:D^2w
 =\delta w\big(B:D^2v+\delta B[Dv,Dv]\big)
 \le C\psi e^{2v}w .
\end{equation}
For every sufficiently large \(R\) and every normalization \(N>0\),
set \(U_R(y)=u(Ry)/N\), \(z_R=U_R^\theta\), and \(B^{(R)}(y)=B(Ry)\).
By \eqref{upper}, \eqref{subharm}, \eqref{pw} and \(2a=\ell-2\),
on the fixed annulus \(\mathcal A=\{1/2<|y|<2\}\) we have
\begin{equation}\label{scale}
 \Delta U_R>0,\qquad B^{(R)}:D^2z_R\le C_1 z_R,\qquad
 \lambda_0 I\le B^{(R)}\le\Lambda_0 I ,
\end{equation}
where \(C_1>0\) is independent of \(R,N\).
Only the values of \(\psi\) have been used.

\subsection*{From high values to uniform bounds on spheres}

We give the elementary measure estimate needed for \eqref{scale}.
It avoids a gradient estimate and also avoids any regularity
assumption on the rescaled coefficients.

\begin{lemma}\label{contact}
Let \(z\ge0\) be \(C^2\) on a neighborhood of
\(\overline{B_\rho(x)}\), \(0<\rho\le1\), and suppose
\(B:D^2z\le C_1z\), \(\lambda_0 I\le B\le\Lambda_0 I\) there.
If \(z(x)\le1-\eps\) for \(0<\eps<1\), then
\[
 \big|\{z\le1-3\eps/4\}\cap B_\rho(x)\big|
 \ge c_2\eps^{n/2}|B_\rho(x)|
\]
with \(c_2>0\) depending only on \(n,\lambda_0,\Lambda_0,C_1\).
\end{lemma}

\begin{proof}
For each \(\xi\in\overline{B_{\rho\sqrt\eps/4}(x)}\) minimize
\(z(y)+K|y-\xi|^2\) on \(\overline{B_\rho(x)}\), with \(K=4/\rho^2\).
The value at \(x\) is at most \(1-3\eps/4\), while boundary values
are at least \(9/4\). The compact set \(E\) of all contact points
lies in the interior and satisfies \(z\le1-3\eps/4\).
At a contact, the map \(\Phi(y)=y+Dz(y)/(2K)\) satisfies
\[
 \Phi(y)=\xi,\qquad D\Phi=I+D^2z/(2K)\ge0,\qquad
 \lambda_0\tr D\Phi\le B:D\Phi\le n\Lambda_0+C_1/(2K).
\]
Thus \(\det D\Phi\) is bounded above by a fixed constant on \(E\).
The area formula gives
\[
 |B_{\rho\sqrt\eps/4}(x)|\le|\Phi(E)|
 \le\int_E|\det D\Phi|\dd y\le C|E|,
\]
which proves the assertion.
\end{proof}

\begin{prop}\label{spheres}
For \(k<n\), let \(v\) be any entire solution of \eqref{equiv-form} and \(u=e^{mv}\).
\begin{enumerate}
\item If \(M=\sup_{\R^n}u<\infty\), then \(u(x)\to M\)
as \(|x|\to\infty\).
\item If \(\sup_{\R^n}u=\infty\), then there are \(R_j\to\infty\)
with \(\min_{|x|=R_j}u(x)\to\infty\).
\end{enumerate}
\end{prop}

\begin{proof}
\emph{Bounded case.}
The mean of \(u\) on \(B_R(0)\) tends to \(M\). Indeed, for every
fixed \(x_0\) the mean over \(B_R(x_0)\) is at least \(u(x_0)\)
by subharmonicity, and the two means differ by \(o(1)\) since \(u\)
is bounded and the relative volume of the symmetric difference
tends to zero. Now take the supremum in \(x_0\).
With \(N=M\) we thus have
\[
 0<U_R\le1,\qquad \int_{B_2(0)}(1-U_R)\dd y\longrightarrow0 .
\]
If some \(z_R=U_R^\theta\) stayed below \(1-\eps\) at a point of
\(\sph\) along a sequence, Lemma~\ref{contact} with \(\rho=1/4\)
would give a set of fixed positive volume on which
\(1-U_R\ge1-(1-3\eps/4)^{1/\theta}>0\).
This contradicts the integral limit. Hence \(U_R\to1\)
uniformly on \(\sph\).

\smallskip
\noindent\emph{Unbounded case.}
Let \(M(R)=\max_{\overline{B_R(0)}}u=\max_{|x|=R}u\), which increases
to infinity. Set \(d=ma\). For every fixed \(0<\eta<1/8\) there
are arbitrarily large \(R\) such that
\begin{equation}\label{good}
 M((1+\eta)R)\le(1+\eta)^{d+1}M(R).
\end{equation}
Otherwise iteration on a geometric sequence would violate
\(M(R)\le C(1+R)^d\) from \eqref{upper}.

For these \(R\), take \(N=M((1+\eta)R)\) in \eqref{scale} and
choose \(e\in\sph\) with \(u(Re)=M(R)\). Then \(U_R\le1\)
on \(B_\eta(e)\). By subharmonicity and \eqref{good},
\begin{equation}\label{average}
 \frac1{|B_\eta(e)|}\int_{B_\eta(e)}(1-U_R)\dd y
 \le 1-U_R(e)\le1-(1+\eta)^{-(d+1)} .
\end{equation}
If \(z_R(x)\le1/2\) at any \(x\in B_{\eta/2}(e)\),
Lemma~\ref{contact} on \(B_{\eta/2}(x)\) with \(\eps=1/2\)
bounds the left side below by
\(c_2\,2^{-3n/2}(1-(5/8)^{1/\theta})>0\).
Choose \(\eta\) small enough that the right side of \eqref{average}
is less than this constant, and keep it fixed.
Thus \(z_R\ge1/2\) throughout \(B_s(e)\) with \(s=\eta/2\).

We propagate this bound along the unit sphere. For \(\xi\in\sph\)
and \(s\le\rho=|y-\xi|\le4s\), put
\[
 b(\rho)=\frac{(s/\rho)^\nu-4^{-\nu}}{1-4^{-\nu}} .
\]
This annulus lies in \(\mathcal A\). For sufficiently large \(\nu\),
\[
 (B^{(R)}:D^2-C_1)b\ \ge\
 \frac{(s/\rho)^\nu}{1-4^{-\nu}}
 \left(\frac{\nu((\nu+2)\lambda_0-n\Lambda_0)}{\rho^2}-C_1\right)
 \ge0 .
\]
This follows by differentiating \(\rho^{-\nu}\) and using \(\rho<1\).
Hence if \(z_R\ge b_0>0\) on \(B_s(\xi)\), comparison with
\(b_0 b(\rho)\) on the annulus gives
\(z_R\ge b_0 b(2s)\) on \(B_{2s}(\xi)\).
Indeed, a positive interior maximum of \(b_0 b-z_R\) would contradict
the sign of the operator with zero order coefficient \(-C_1<0\).
A chain of at most \(\lceil\pi/s\rceil+1\) steps of length at most
\(s\) along a great circle connects \(e\) to any point of \(\sph\).
Since \(b(2s)>0\) is fixed, \(\min_{\sph} z_R\ge c_3>0\)
independently of the chosen \(R\).
It follows that \(\min_{|x|=R}u(x)\ge c_3^{1/\theta}M((1+\eta)R)\)
along the radii in \eqref{good}. This proves the second assertion.
\end{proof}

\subsection*{Radial barriers and the classification}
Here is a useful radial inequality for \(k<n\). Choose a small
\(\eta\in(0,2a]\) such that
\[
 E_\eta=\operatorname{diag}
 \left(-\frac{n-1}{n-2}\eta,\,
       2-\frac{\eta}{n-2},\ldots,2-\frac{\eta}{n-2}\right)
       \in\Gamma_k .
\]
This is possible because \(E_0\in\Gamma_k\) for \(k<n\).
By \eqref{radial}, whenever \(p>0\) and \(q\ge-\eta p\),
\begin{equation}\label{pbound}
 W[g]\in\Gamma_k,\qquad F(W[g])\ge F(E_\eta)\,p/r^2 .
\end{equation}
Write \(D_r=1+r^2\). The tail and positivity give global bounds
\(c D_r^{-1-a}\le\psi(x)\le C D_r^{-1-a}\).

\begin{rem}
The inequality \eqref{pbound} also gives a short alternative to the
construction of Section~\ref{bounded-solns}.
For prescribed \(\beta\in\R\), put
\[
 g(r)=\beta-\frac{A_0}{\eta}D_r^{-\eta/2},\qquad
 p=A_0 r^2D_r^{-1-\eta/2},\qquad q/p=2-(2+\eta)r^2/D_r\ge-\eta .
\]
Taking \(A_0\) large in \eqref{pbound} yields
\(F(W[g])\ge c_0\psi e^{2g}\) globally. At zero the Hessian is
\(A_0 I\), so admissibility holds there as well. The constant \(\beta\)
bounds \(g\) from above. Exhaustion therefore gives an entire solution
with limit \(\beta\), corresponding to \(\alpha=\exp(m\beta)\).
The integral construction in Section~\ref{bounded-solns} uses only
the finiteness of the first moment of a smooth radial majorant,
whereas this particular barrier uses the power bound.
\end{rem}

\begin{proof}[Proof of Theorem~\ref{main-less}]
If \(u\) is bounded, Proposition~\ref{spheres} gives
\(u(x)\to\sup u>0\). Theorem~\ref{bounded-existence} therefore
exhausts this class.
The function \(G(r)=(a/2)\log D_r\) satisfies
\(p=ar^2/D_r\), \(q=2ar^2/D_r^2\). Formulae \eqref{pbound}
and \eqref{radial} show
\[
 W[G]\in\Gamma_k,\qquad
 F(W[G])\asymp D_r^{-1}\asymp\psi(x)e^{2G}.
\]
At the origin \(D^2G=aI\). Hence \(G-C\) and \(G+C\) are ordered
lower and upper barriers for large \(C\), giving an entire solution
in the class \eqref{rate}.

We show that every solution unbounded above lies in this class.
For \(R\ge1\) define a bounded radial function \(G_R\) by
\[
 G_R(0)=h,\qquad
 p_R=rG_R'(r)=\frac{ar^2}{D_r}(1+r^2/R^2)^{-\eta/2}.
\]
It is smooth at zero with Hessian \(aI\), and
\(
 q_R/p_R=2/D_r-\eta r^2/(R^2+r^2)\ge-\eta
\)
where \(q_R=r\,dp_R/dr\). Thus
\[
 F(W[G_R])\ge c D_r^{-1}(1+r^2/R^2)^{-\eta/2}.
\]
For \(r\le R\) we have \(G_R(r)\le h+G(r)\). For \(r\ge R\),
integrating \(p_R\le a(R/r)^\eta\) gives
\(G_R(r)\le h+G(R)+a/\eta\). Consequently
\[
 c_0\psi(x)e^{2G_R(r)}
 \le C e^{2h}D_r^{-1}
 \begin{cases}
 1 & (r\le R),\\
 (R/r)^{2a} & (r\ge R).
 \end{cases}
\]
Since \(\eta\le2a\), a single sufficiently negative \(h\) makes
all \(G_R\) lower barriers. For fixed \(R\), Proposition~\ref{spheres}
gives arbitrarily large spheres on which \(v\ge G_R\). Comparing
on the enclosed balls gives \(v\ge G_R\) everywhere. Letting
\(R\to\infty\) at fixed \(r\) yields \(v\ge h+G(r)\).
Together with \eqref{upper} this proves \eqref{rate}.
Lemma~\ref{unified} with \(g(t)=at\) proves uniqueness.

For \(\alpha_1<\alpha_2\), the limits at infinity give the order
\(u_{\alpha_1}\le u_{\alpha_2}\le U\) by comparison on balls.
The inequalities are strict by Proposition~\ref{strict-alt}.
The family \(m^{-1}\log u_\alpha\) for \(\alpha\ge1\) is locally
bounded between \(m^{-1}\log u_1\) and \(v_*\).
By Proposition~\ref{exhaustion} its increasing limit is an entire
solution and convergence is locally uniform. In the positive variable
the limit dominates solutions with arbitrarily large finite limits,
so it must be \(U\).
\end{proof}

\begin{exmp}
The angular oscillation of \(v_*\) need not vanish. Set
\[
 V(x)=\frac a2\log(1+|x|^2)+
      \eps\frac{x_1}{\sqrt{1+|x|^2}},\qquad
 \psi(x)=c_0^{-1}e^{-2V(x)}F(W[V](x)).
\]
For \(\eps=0\), \(D_r W[G]\) stays in a compact subset of
\(\Gamma_k\) by the bounds just proved. The added function has
first and second derivatives bounded by \(C|\eps|D_r^{-1/2}\)
and \(C|\eps|D_r^{-1}\), respectively, so \(D_r W[V]\) changes
by \(O(|\eps|)\) uniformly. For small nonzero \(\eps\) this defines
a smooth positive datum satisfying \eqref{tail}. Its unbounded solution
has limiting spherical oscillation \(2|\eps|\).
\end{exmp}

\section{Classification when $k=n$}\label{detsec}

The exponent \(\delta\) in \eqref{pw} vanishes when \(k=n\).
We now use the positive definiteness of \(W[v]\) in the gradient
direction and in the radial direction separately.
The next local estimate is useful when the determinant approaches
zero. All derivatives in the lemma are Euclidean.

\begin{lemma}\label{local}
Suppose \(V\in C^2(B_{4s}(x_0))\), \(W[V]>0\), and
\((\det W[V])^{1/n}\le F_0\) there. If \(w=L-V>0\) for a constant
\(L\), then
\begin{equation}\label{harnack}
 \sup_{B_s(x_0)} w\le C_n\inf_{B_s(x_0)} w+C_n s^2 F_0 .
\end{equation}
The constant does not depend on a positive lower bound for the
determinant.
\end{lemma}

\begin{proof}
At \(DV\ne0\), put \(\xi=DV/|DV|\). The quadratic gradient terms
cancel in this direction, so
\[
 \Delta_n V:=\operatorname{div}(|DV|^{n-2}DV)
  =(n-2)|DV|^{n-2}W[V](\xi,\xi)>0.
\]
At \(DV=0\) the divergence vanishes since \(n>2\).
Thus \(\Delta_n w\le0\). Test this inequality by
\(\eta^n w^{1-n}\), where the nonnegative cutoff \(\eta\) equals
one on \(B_{2s}(x_0)\), is supported in \(B_{3s}(x_0)\), and
\(|D\eta|\le C/s\). Integration by parts and H\"older's inequality give
\[
 (n-1)\int\eta^n |D\log w|^n
 \le n\int\eta^{n-1}|D\log w|^{n-1}|D\eta|,
 \qquad
 \int_{B_{2s}(x_0)} |D\log w|^n\le C_n .
\]
Hence there is \(\rho\in(s,2s)\) such that
\(\rho\int_{\partial B_\rho(x_0)}|D\log w|^n\le C_n\).
Scaling this sphere to unit radius and using the Sobolev--Morrey
inequality on the \((n-1)\)-sphere with exponent \(n\) yields
\[
 \osc_{\partial B_\rho(x_0)}\log w
 \le C_n\left(\rho\int_{\partial B_\rho(x_0)}
                  |D\log w|^n\right)^{1/n}\le C_n .
\]
For completeness, on the unit sphere of dimension \(d=n-1\),
integrating \(f(x)-f(y)\) along shortest geodesics and then in \(y\)
bounds \(|f(x)-\operatorname{avg} f|\) by
\(C_d\int |\nabla f(y)|\,\operatorname{dist}(x,y)^{1-d}\dd y\).
Indeed the radial weight in polar coordinates is
\(\int_r^\pi\sin^{d-1}t\dd t/\sin^{d-1}r\le C_d r^{1-d}\).
H\"older's inequality applies since \((d-1)n/(n-1)<d\).

By \eqref{subharm}, \(V\) has no interior maximum, so
\(\min_{\overline B_\rho}w=\min_{\partial B_\rho}w\).
For the other direction take \(\kappa>(n-2)F_0/(4(n-1))\).
An interior minimum of \(V-\kappa|x-x_0|^2\) would give
\(D^2 V\ge2\kappa I\) and therefore
\(W[V]\ge4\kappa(n-1)I/(n-2)\), a contradiction.
It follows that
\[
 \sup_{B_s}w\le\max_{\partial B_\rho}w+\kappa\rho^2
 \le C_n\min_{\partial B_\rho}w+\kappa\rho^2
 \le C_n\inf_{B_s}w+\kappa\rho^2 .
\]
Letting \(\kappa\) decrease to its threshold proves \eqref{harnack}.
\end{proof}

\subsection*{The limiting slope and the angular oscillation}

\begin{prop}\label{rigidity}
Let \(k=n\) and assume \eqref{tail}. Every admissible entire
solution of \eqref{equiv-form} satisfies
\begin{equation}\label{osc}
 \lim_{R\to\infty}\osc_{|x|=R}v=0
\end{equation}
and admits the uniform limit \eqref{slope} with \(0<b\le a\).
\end{prop}

\begin{proof}
\emph{The spherical maximum.}
Let \(t=\log r\), \(Y(t,\omega)=v(e^t\omega)\), and
\(M(t)=\max_{\omega\in\sph}Y(t,\omega)\).
In the radial direction \(e_r\) we have
\begin{equation}\label{rr}
 (n-2)r^2 W[v](e_r,e_r)
  =(n-1)Y_{tt}+\Delta_{\sph}Y+(n-2)|\nabla_{\sph}Y|^2>0 .
\end{equation}
In particular \(M\) is convex. To see this, join two values of \(M\)
by an affine function \(\lambda(t)\). If \(Y-\lambda\) had a positive
maximum in the intervening cylinder, then at this interior maximum
\(Y_{tt}\le0\), \(\Delta_{\sph}Y\le0\) and \(\nabla_{\sph}Y=0\),
contradicting \eqref{rr}. Since \(M(-\infty)=v(0)\) and
\(M(t)\le at+C\) for large \(t\), all secant slopes lie in \([0,a]\).
The one-sided slopes tend at \(+\infty\) to some \(b\in(0,a]\).
Indeed \(M\) is nonconstant by strict subharmonicity of \(u\),
so at least one secant slope is positive. In particular
\(M(t)/t\to b\).
Consequently
\begin{equation}\label{affine}
 M(T+s)-M(T)\longrightarrow bs
 \quad\text{uniformly for \(s\) in bounded intervals}.
\end{equation}

\smallskip
\noindent\emph{Compactness on annuli.}
Let \(R=e^T\) and put \(V_T(y)=v(Ry)-M(T)\).
On \(\mathcal A=\{1/2<|y|<2\}\) and for all large \(T\),
\begin{equation}\label{rescale}
 V_T\le a\log 2,\qquad W[V_T]>0,\qquad
 (\det W[V_T])^{1/n}=c_0 R^2\psi(Ry)e^{2v(Ry)}\le C .
\end{equation}
The last bound uses \eqref{tail}, \eqref{upper} and \(2+2a=\ell\).
Set \(L=1+a\log 2\). At some point of the unit sphere,
\(L-V_T=L\). A finite chain of overlapping balls in \(\mathcal A\)
and \eqref{harnack} bound \(L-V_T\) from above on
\(K=\{2/3\le |y|\le3/2\}\), uniformly in \(T\).
Indeed one can cover the connected compact annulus \(K\) by a fixed
finite family of balls whose fourfold enlargements lie in \(\mathcal A\).
The bound at a point of intersection supplies the required upper
bound for the infimum on the next ball.

For a ball with \(B_{4s}\subset K\), apply \eqref{harnack} with
\(L\downarrow\sup_{B_{4s}}V_T\). Writing \(M_j=\sup_{B_{js}}V_T\),
\(m_j=\inf_{B_{js}}V_T\), this gives
\[
 M_4-m_1\le C_n(M_4-M_1)+Cs^2 .
\]
Increasing \(C_n\) to be greater than one and rearranging yields
\begin{equation}\label{decay}
 \osc_{B_s}V_T\le(1-C_n^{-1})\osc_{B_{4s}}V_T+Cs^2 .
\end{equation}
Iteration at radii decreasing by factors of four gives uniform
equicontinuity on \(K'=\{3/4\le |y|\le4/3\}\). In fact the
initial oscillation is uniformly bounded, and the errors form a
convolution of two geometrically decreasing sequences.

\smallskip
\noindent\emph{Rigidity of the limit.}
From any sequence \(T_j\to\infty\), take a subsequence with
\(V_{T_j}\to V_\infty\) uniformly on \(K'\).
Write \(s=\log|y|\), \(y=e^s\omega\), and set
\[
 Z_j(s,\omega)=
 \exp\big((n-2)(V_{T_j}(e^s\omega)-bs)\big),\qquad
 \mathcal L=(n-1)\partial_{ss}+\Delta_{\sph}.
\]
By \eqref{rr}, with \(Y\) evaluated at \((T_j+s,\omega)\),
\[
 \frac{\mathcal L Z_j}{(n-2)Z_j}
  =(n-1)Y_{tt}+\Delta_{\sph}Y+(n-2)|\nabla_{\sph}Y|^2
       +(n-1)(n-2)(Y_t-b)^2>0 .
\]
By \eqref{affine} the continuous limit \(Z_\infty\) is at most one,
and \(\max_\omega Z_\infty(0,\omega)=1\).
The strong maximum principle for subharmonic functions on the
open cylinder therefore gives \(Z_\infty\equiv1\).

Here is a direct justification of the last step that only uses
uniform convergence. For \(y=e^s\omega\) the operator is
\(\mathcal L=|y|^2 Q(y):D_y^2\), where
\(Q(y)=I+(n-2)\omega\otimes\omega\) and
\(Q:D^2f=\sum_{i,j}Q_{ij}\partial_{ij}f\).
On \(K'\) let \(\eps_j=\max(0,\sup_{K'}Z_j-1)\to0\).
Then \(g_j=1+\eps_j-Z_j\ge0\) and \(Q:D^2g_j<0\).
If \(1-Z_\infty>0\) at any interior point, \(g_j\) is bounded
below by some \(\delta>0\) on a small ball \(B_\rho(z)\) for all
large \(j\). On \(\rho<d=|y-z|<4\rho\) compare from below with
\[
 \delta\,\frac{(\rho/d)^\nu-4^{-\nu}}{1-4^{-\nu}},
 \qquad \nu>2n .
\]
Its \(Q\)-trace of the Hessian is positive because
\(Q:D^2d^{-\nu}\ge\nu d^{-\nu-2}(\nu+2-\tr Q)>0\).
The comparison gives a uniform positive lower bound on
\(B_{2\rho}(z)\). Along a compact path inside the open annulus to
a point where \(Z_\infty=1\), choose \(\rho\) small enough that all
fourfold balls remain inside. A finite chain transfers a positive
lower bound to that point, a contradiction.

In particular \(V_\infty=0\) on \(\sph\). This holds for a subsequence
of every sequence of translates, proving \eqref{osc}.
Since \(M(t)/t\to b\), the same limit holds uniformly for
\(Y(t,\omega)/t\), proving \eqref{slope}.
\end{proof}

\subsection*{From slope to uniqueness}

\begin{proof}[Proof of Theorem~\ref{main-det}]
Existence for every slope follows from Proposition~\ref{det-existence}.
Let \(v\) be an arbitrary solution with the limiting slope \(b\)
given by Proposition~\ref{rigidity}. Write \(H_b\) for the corresponding
function in \eqref{det-profile}. We first improve
\(v-H_b=o(t)\) to \(v-H_b=O(1)\), where \(t=\log r\).
Put \(p=H_b'(t)\), \(q=H_b''(t)\).
Choose \(T>1\) so that \(b/2\le p\le 2b\) for \(t\ge T\).
For \(0<\eps<b/4\) consider
\[
 H_b(t)-\eps t-C,\qquad H_b(t)+\eps t+C .
\]
The change in \eqref{det-cylinder} replaces \(p\) by \(p\pm\eps\)
and leaves \(q\) fixed. Thus the new tensors are positive definite
and their determinants are comparable to the old one uniformly
in \(\eps\) on \(t\ge T\). By the estimate following \eqref{det-profile} a single large \(C\)
makes these a lower and an upper barrier on the exterior and ensures
the required order at \(t=T\). For fixed \(\eps\) their order relative
to \(v\) at infinity follows from \(v-H_b=o(t)\) uniformly. Comparison
on annuli followed by \(\eps\downarrow0\) proves \(v=H_b+O(1)\).

Hence Lemma~\ref{unified} applies with \(g(t)=bt\) for \(b<a\)
and with \(g(t)=at-(\log t)/n\) for \(b=a\) on a sufficiently
far exterior region. This proves uniqueness for every slope and
also proves \eqref{endpoint}. If \(b<a\), convexity of the spherical
maximum implies that \(M(t)-bt\) is nonincreasing. It is now bounded
below at infinity, so it has a finite limit \(C_b\). Combining
this limit with \eqref{osc} gives \eqref{slow}.

For \(0<b_1<b_2\le a\) the difference \(v_{b_2}-v_{b_1}\)
tends uniformly to \(+\infty\). Propositions~\ref{compare}
and~\ref{strict-alt} imply \(v_{b_1}<v_{b_2}\) throughout the
space. As \(b\uparrow a\), Proposition~\ref{exhaustion} gives
local uniform convergence to an entire solution between every
\(v_{b_0}\), \(0<b_0<a\), and \(v_a\). Its slope is at least
\(b_0\) for every \(b_0<a\), hence equals \(a\).
Uniqueness identifies the limit with \(v_a\).
\end{proof}

\begin{cor}\label{data-order}
For \(\psi_1\le\psi_2\) satisfying \eqref{tail} with the same
\(\ell\), the maximal solutions satisfy \(U_2\le U_1\). The same
order holds for solutions of the same finite limit when \(k<n\),
and of the same slope when \(k=n\).
\end{cor}
\begin{proof}
Use Corollary~\ref{at-infinity} for finite limits and
Corollary~\ref{comparison-data} for the unbounded classes, with
the growth functions in \eqref{rate}, \eqref{slow} and
\eqref{endpoint}.
\end{proof}

\section{Radial data and the initial value at the origin}\label{radialsec}

If \(O\) is orthogonal and \(\psi(Ox)=\psi(x)\), then \(v(Ox)\)
is a solution with exactly the same asymptotic parameter as \(v(x)\).
Theorems~\ref{main-less} and~\ref{main-det} give \(v(Ox)=v(x)\).
Conversely the identity
\(\psi=c_0^{-1}e^{-2v}F(W[v])\) shows that every orthogonal symmetry
of the solution is a symmetry of the datum. This proves the first
assertion of Corollary~\ref{radial-cor}.

Now suppose \(\psi\) is radial. For a regular radial solution
\(v(x)=V(r)\), \eqref{subharm} and \(u_r(0)=0\) give
\((r^{n-1}u_r)'>0\). Thus \(V'(r)>0\) for \(r>0\). Put
\[
 t=\log r,\qquad Y(t)=V(e^t),\qquad
 p=\dot Y,\quad q=\dot p,\quad S=p(p+2),\quad H=c r^2\psi(r)e^{2Y},
\]
where the constant \(c\) is specified below.
We record how the two different families arise from the initial
value \(h=V(0)\).

\subsection*{The admissible branch of the radial equation}
If \(k<n\), set
\[
 A=\frac1{n-2},\qquad D=\frac{n+k(n-2)}{(n-2)(n-k)},\qquad
 c=c_0\binom{n-1}{k}^{-1/k}.
\]
By \eqref{radial} the radial equation is
\begin{equation}\label{rad-ode}
 (S+Aq)^{k-1}(S+Dq)=H^k,\qquad q>-S/D .
\end{equation}
Indeed, the \(j\)-th symmetric function of \(r^2W[v]\) equals
\(\binom{n-1}{j}(S+Aq)^{j-1}(S+D_jq)\), where \(D_j\) is obtained
by replacing \(k\) by \(j\) in \(D\). Since \(0<A<D_j\le D\) for
\(1\le j\le k\), this branch is admissible. Conversely, for
\(q\le0\) positivity of the trace forces the tangential eigenvalue
to be positive, so \(\sigma_k>0\) forces \(q>-S/D\).
For \(q>0\) the assertion is immediate.

For \(k=n\) set \(c=(n-2)c_0/(n-1)^{1/n}\).
By \eqref{det-cylinder} the equation becomes
\begin{equation}\label{det-ode}
 q\big(q+(n-2)S\big)^{n-1}=H^n,\qquad q>0 .
\end{equation}
In either case the left side increases strictly from zero to
infinity on the indicated branch for \(S\ge0\). The root
\(q=G(S,H)\) is smooth for \(H>0\), and
\[
 G_H>0,\qquad G_S<0,\qquad G(\lambda S,\lambda H)=\lambda G(S,H)
 \quad(\lambda>0).
\]
Moreover \(q\le C H\), since for \(q\ge0\) one can discard
\(S\) on the left of either equation.

\subsection*{Shooting from the origin}
\begin{lemma}\label{shoot}
For each \(h\in\R\) there is a unique regular radial solution \(V_h\)
with \(V_h(0)=h\), \(V_h'(0)=0\) on a maximal interval
\([0,R_h)\). It depends continuously on \(h\) on compact subintervals
of its interval of existence, together with its first derivative.
If \(R_h<\infty\), then \(V_h(r)\to+\infty\) as \(r\uparrow R_h\).
If \(h_2>h_1\), then on their common interval, for \(r>0\),
\begin{equation}\label{strict}
 r V_{h_2}'(r)>r V_{h_1}'(r),\qquad
 V_{h_2}(r)-V_{h_1}(r)>h_2-h_1 .
\end{equation}
\end{lemma}

\begin{proof}
To handle the origin set \(y=V'(r)/r\). Then
\[
 V(r)=h+\int_0^r s y(s)\dd s,\qquad
 r y'=\mathcal H(r,y,V):=G(2y+r^2y^2,c\psi(r)e^{2V})-2y .
\]
At \(r=0\) the tensor is \(\frac{2(n-1)}{n-2}y_0 I\), so the necessary
initial value is
\[
 y_0=\frac{(n-2)c_0\psi(0)e^{2h}}{2(n-1)\binom nk^{1/k}}>0 .
\]
In particular \(\mathcal H(0,y_0,h)=0\) and
\(\mu=-\partial_y\mathcal H(0,y_0,h)>0\).
For \(y\) continuous near zero denote the integral above by \(V[y]\),
including the term \(h\). Solve the fixed point equation
\begin{equation}\label{contract}
 y(r)=y_0+r^{-\mu}\int_0^r s^{\mu-1}
 \big\{\mathcal H(s,y(s),V[y](s))+\mu(y(s)-y_0)\big\}\dd s .
\end{equation}
On a small closed ball about the constant \(y_0\) in \(C[0,\rho]\)
with \(y(0)=y_0\), the expression in braces has partial derivative
in \(y\), holding \(V\) fixed, of absolute value at most \(\mu/4\).
Also \(\norm{V[y]-V[\tilde y]}_\infty
\le(\rho^2/2)\norm{y-\tilde y}_\infty\).
Thus the map has Lipschitz constant at most
\(1/4+C\rho^2/\mu<1/2\) for small \(\rho\).
Its displacement of the constant function tends to zero with \(\rho\),
so it maps the ball into itself. The value at zero is defined by
continuity. These estimates hold uniformly for nearby \(h\) after
writing \(y=y_0(h)+z\), giving continuous dependence by contraction.
The fixed point satisfies \(ry'\to0\), so \(V''=y+ry'\to y_0\),
and hence defines a \(C^2\) radial function at the origin. Every
regular solution satisfies \eqref{contract} by integration.

Away from zero use the smooth system \(\dot Y=p\),
\(\dot p=G(p(p+2),H)\). We have \(p>0\) by \eqref{subharm}.
If \(V\) stays bounded at a finite positive endpoint,
the inequality \(\dot p\le C H\) bounds \(p\), and \(H\) stays in a compact subinterval
of \((0,\infty)\) near that endpoint. Ordinary continuation then
extends the solution, proving the blow-up assertion.

Finally \(y_0\) increases strictly with \(h\), giving the strict order
of the two \(p\)'s near zero. At a first contact \(p_2=p_1\) one would
have \(Y_2>Y_1\), hence \(H_2>H_1\) and
\(\dot p_2-\dot p_1>0\), a contradiction. Integration gives
\eqref{strict}.
\end{proof}

\begin{proof}[Proof of the remaining assertions of Corollary~\ref{radial-cor}]
Let \(h_*\) be the central value of the maximal solution in
the logarithmic variable. If \(h<h_*\), \eqref{strict} bounds
\(V_h\) from above by \(V_{h_*}\) on its interval of existence.
The finite-radius blow-up alternative in Lemma~\ref{shoot} therefore
implies \(R_h=\infty\). If \(h>h_*\), maximality precludes an
entire solution. Thus \(R_h<\infty\), with \(V_h(r)\to\infty\)
at its endpoint. Moreover \(R_h\to\infty\) as \(h\downarrow h_*\)
by continuous dependence on compact subintervals. In particular every
entire solution is uniquely parametrized by \(h\in(-\infty,h_*]\).

When \(k<n\), the finite limits of \(V_h\) for \(h<h_*\) are
strictly increasing in \(h\) by \eqref{strict}, and exhaust \(\R\)
by Theorem~\ref{main-less}. When \(k=n\), \eqref{det-ode} implies
that \(p\) is strictly increasing. Since \(Y(t)/t\to b\), it follows
by integration that \(p(t)\uparrow b\). The slopes increase strictly
with \(h\) by Theorem~\ref{main-det}. This last assertion can also
be seen directly. If \(h_2>h_1\) gave the same slope, set
\(\tau=\exp(2(h_2-h_1))>1\). Then \(H_2\ge\tau H_1\) by
\eqref{strict} and \(S_2/S_1\to1\), so eventually
\[
 q_2=G(S_2,H_2)\ge G(\tau S_1,\tau H_1)=\tau q_1.
\]
The positive difference \(p_2-p_1\) would eventually be strictly
increasing and yet tend to zero. In both cases the central value
and the parameter at infinity are related by a continuous strictly
increasing bijection on the respective intervals.

Now let \(k=n\) and \(0<b<a\), and put \(s=2n(a-b)\).
For a fixed solution write \(Z=Y-at\) and \(P(t)=e^{\ell t}\psi(e^t)\).
By \eqref{tail}, \(P\) is bounded above and below by positive
constants for large \(t\). Equation \eqref{det-ode} gives
\begin{equation}\label{exact}
 q=\frac{(cP(t))^n e^{2nZ}}{\big(q+(n-2)p(p+2)\big)^{n-1}},
 \qquad 0<q\le cP(t)e^{2Z}.
\end{equation}
In particular \(q\) is bounded by \eqref{upper}. Since \(p\to b>0\),
the denominator in \eqref{exact} stays bounded above and away from
zero for large \(t\).

Since \(p<b\), integration gives \(Y(t)\le bt+C\) for \(t\ge0\).
Thus \eqref{exact} gives \(q=O(e^{-s t})\).
Integrating at infinity yields
\[
 b-p(t)=\int_t^\infty q(\tau)\dd\tau=O(e^{-s t}),\qquad
 Y(t)-bt=C_b+\int_t^\infty (\tau-t)q(\tau)\dd\tau
\]
with a finite \(C_b\). This proves \eqref{radialrate}. If \(P(t)\to L>0\),
the same identity gives the next term
\[
 v_b(r)=b\log r+C_b+
 \frac{(cL)^n e^{2nC_b}}{s^2[(n-2)b(b+2)]^{n-1}}r^{-s}
 +o(r^{-s}),
\]
because \(e^{s t}q(t)\to(cL)^n e^{2nC_b}/[(n-2)b(b+2)]^{n-1}\).

\end{proof}

\begin{rem}\label{critical-energy}
For radial data there is a direct explanation of the logarithmic
term in \eqref{endpoint}. With the notation of \eqref{exact} take
\(b=a\). Now \(\dot Z<0\) and \(\dot Z\to0\). If \(Z\) had a finite
limit, \eqref{exact} would force \(q\) to be bounded below by a
positive constant, contradicting \(p\to a\). Hence \(Z\to-\infty\)
and \(q\to0\). There exist constants \(0<K_-\le K_+\) such that,
for all sufficiently large \(t\),
\[
 K_- e^{2nZ}\le\ddot Z\le K_+ e^{2nZ}.
\]
Multiply by \(-2\dot Z>0\) and integrate from \(t\) to infinity.
We obtain
\[
 \frac{K_-}{n}e^{2nZ(t)}\le\dot Z(t)^2\le
 \frac{K_+}{n}e^{2nZ(t)},\qquad
 \sqrt{nK_-}\le\frac{d}{dt}e^{-nZ(t)}\le\sqrt{nK_+}.
\]
Hence \(e^{-nZ(t)}\asymp t\), which is equivalent to \eqref{endpoint}.
If \(P(t)\to L>0\), \eqref{exact} gives
\[
 \frac{\ddot Z}{e^{2nZ}}\longrightarrow
 \frac{(cL)^n}{[(n-2)a(a+2)]^{n-1}}=K_a .
\]
Taking \(K_\pm=K_a\pm\eps\) on a sufficiently far tail gives
\(e^{-nZ(t)}/t\to\sqrt{nK_a}\). The next result also treats limiting
data that vary with the direction.
\end{rem}

\section{Sharper constants under an additional tail limit}\label{sharpsec}

The following consequences require additional information beyond \eqref{tail}. Write \(S=a(a+2)\).

\begin{prop}\label{sharp}
If \(k<n\) and \(r^\ell\psi(r\omega)\to L>0\) uniformly on \(\sph\),
then
\[
 \lim_{|x|\to\infty}\frac{e^{v_*(x)}}{r^a}
   =\left(\frac{\binom{n-1}{k}^{1/k}S}{c_0 L}\right)^{1/2}.
\]
If \(k=n\) and \(r^\ell\psi(r\omega)\to P(\omega)>0\) uniformly
with \(P\) smooth, let \(A_P=|\sph|^{-1}\int_{\sph}P^n\dd\omega\).
Then
\[
 \lim_{|x|\to\infty}\frac{(\log r)^{1/n}e^{v_a(x)}}{r^a}
 =\left(\frac{(n-1)S^{n-1}}{n(n-2)c_0^n A_P}\right)^{1/(2n)}.
\]
\end{prop}

\begin{proof}
For \(k<n\) take \(H=at\), where \(t=\log r\). For \(k=n\)
choose the smooth mean-zero solution on the sphere of
\[
 \Delta_{\sph}\phi=\frac{n-1}{n}
                  \left(\frac{P^n}{A_P}-1\right).
\]
It exists by the zero integral of the right side. Put
\(H=at-(\log t)/n+t^{-2}\phi(\omega)\).
In either case let \(v\) be the maximal solution in logarithmic variables and
\(D=v-H\), which is bounded for large \(t\).

We describe the tests at infinity. Put \(s=\log t\).
Choose \((s_j,\omega_j)\), \(s_j\to\infty\), approaching the upper
limit of \(D\), and maximize \(D-(s-s_j)^2/s_j\) over \(s\ge s_0>0\)
and the sphere. At maximizing points \(|s-s_j|=O(\sqrt{s_j})\),
so these points are interior for large \(j\), go to infinity,
and \(D\) there tends to its upper limit. The penalty has first
and second \(t\)-derivatives \(o(t^{-1})\), \(o(t^{-2})\) at
these points. For the lower limit minimize \(D+(s-s_j)^2/s_j\)
along a lower-limit sequence. Denote by \(H_j\) the function \(H\)
plus the corresponding signed penalty. At the upper contacts
\(W[v]\le W[H_j]\), and the reverse holds at the lower contacts.

If \(k<n\), \eqref{radial} shows that the eigenvalues of
\(r^2W[H_j]\) tend to \((0,S,\ldots,S)\in\Gamma_k\).
The two inequalities at contact therefore imply
\[
 c_0 L e^{2\limsup D}\le \binom{n-1}{k}^{1/k} S
                  \le c_0 L e^{2\liminf D}.
\]
This proves the first limit.

For \(k=n\), in the radial and orthonormal tangential frame,
\eqref{rr} and the equation for \(\phi\) give
\[
 (r^2W[H_j])_{rr}
  =\frac{n-1}{n(n-2)}\frac{P(\omega)^n}{A_P}\,t^{-2}
       +o(t^{-2}) .
\]
The mixed entries are \(O(t^{-2})\) and the tangential block is
\(S I_{n-1}+o(1)\). Indeed the mixed row equals
\(\nabla_{\sph}\partial_t H_j-(1+\partial_t H_j)\nabla_{\sph}H_j\),
and all angular derivatives of the correction through order two are
\(O(t^{-2})\). Thus both test tensors are positive definite for large
\(j\) and the Schur complement gives
\[
 t^2\det(r^2W[H_j])
    =\frac{(n-1)S^{n-1}}{n(n-2)}\,\frac{P(\omega)^n}{A_P}+o(1).
\]
The same left side for \(v\) equals
\(c_0^n P(\omega)^n e^{2nD}+o(1)\) by \eqref{equiv-form}.
Comparison at the two contacts and cancellation of the positive
factor \(P(\omega)^n\) give the second limit.
\end{proof}

\appendix
\section{A second proof for bounded solutions with radial data}\label{app:cone}

We give a different argument for the bounded branch of
Theorem~\ref{main-less} in the special case
\begin{equation}\label{exact-tail}
 \psi(x)=\psi(|x|),\qquad \psi(r)=r^{-\ell}\quad(r\ge R_0),\qquad
 \ell>2 .
\end{equation}
This proof uses conformal invariance of the limiting cone equation.
The exact power tail gives a fixed smooth right hand side on rescaled
annuli. In contrast, \eqref{tail} alone gives no uniform derivative
bound for the rescaled datum.

\subsection*{Ricci--Schouten conversion}
Set $g_v = e^{2v} g$. The conformal change formula gives
\begin{equation} \label{eq:ricci}
 -\operatorname{Ric}_{g_v} = (n-2) W[v],
 \qquad
 \lambda_{g_v} \big( - \operatorname{Ric}_{g_v} \big)
       = (n-2) e^{-2v} \lambda\big( W[v] \big).
\end{equation}
In the notation of \cite{ChuLiLi2024}, the Euclidean conformal Hessian is
\[
 A[v]=e^{-2v}\left(-D^2v+Dv\otimes Dv-\tfrac12|Dv|^2 I\right)
      =A^u,\qquad u=e^{mv}.
\]
Its eigenvalues are those of the Schouten tensor $A_{g_v}$ with
respect to $g_v$. The identity
$\operatorname{Ric}_g = (n - 2) A_g + \operatorname{tr}_g(A_g) g$ gives
\begin{equation} \label{eq:T}
 \lambda_{g_v} \big( -\operatorname{Ric}_{g_v} \big) = T \lambda\big( - A[v] \big),
 \qquad T = (n-2) I + \mathbf{1} \otimes \mathbf{1}.
\end{equation}

Define
\[
 {\widetilde\Gamma}_k := T^{-1} \Gamma_k, \qquad
 f(\lambda) := \sigma_k^{1/k}(T \lambda), \quad \lambda \in {\widetilde\Gamma}_k.
\]
Then \eqref{equiv-form} is equivalent to
\begin{equation} \label{eq:converted}
f \Big( \lambda \big( - A[v] \big) \Big) = (n - 2) c_0 \psi\big( |x| \big).
\end{equation}

\begin{lemma} \label{lem:cone}
For $1 \leq k < n$, the cone $\widetilde\Gamma_k$ is open, convex and
symmetric, and satisfies ${\widetilde\Gamma}_k + \Gamma_n \subset \widetilde\Gamma_k$, and
\[
 - \lambda^* \in {\widetilde\Gamma}_k, \qquad \lambda^* = (1, -1, \ldots, -1).
\]
\end{lemma}

\begin{proof}
The matrix $T$ is invertible and commutes with permutations, so
$T^{-1} \Gamma_k$ is open, convex and symmetric. If $\eta \in \Gamma_n$,
each component of $T \eta = (n - 2) \eta + (\sum_i \eta_i) \mathbf{1}$ is positive.
Also $\sum_i(T\lambda)_i=2(n-1)\sum_i\lambda_i$. Thus
$\Gamma_n\subset\widetilde\Gamma_k\subset\Gamma_1$.
Since $\Gamma_k + \Gamma_n \subset \Gamma_k$, we have ${\widetilde\Gamma}_k + \Gamma_n \subset {\widetilde\Gamma}_k$. Finally,
\[
 T( - \lambda^* ) = \big( 0, 2(n-2), \ldots, 2(n-2) \big).
\]
For $1 \leq j \leq k \leq n - 1$,
\[
 \sigma_j \big( T(- \lambda^*) \big) = {n - 1 \choose j} \big( 2(n-2) \big)^j > 0.
\]
Thus $T(- \lambda^*) \in \Gamma_k$, and $- \lambda^*$ is an interior
point of ${\widetilde\Gamma}_k$.
\end{proof}

\begin{rem} \label{rem:det}
For $k = n$, the vector $T(- \lambda^*) \in \partial\Gamma_n$, so the theorem of \cite{ChuLiLi2024} used below does not apply to the determinant case.
\end{rem}

\subsection*{Annular estimates and the degenerate Liouville theorem}
For clarity, the function \(f\) in \eqref{eq:converted} is symmetric,
positive and elliptic on \(\widetilde\Gamma_k\), and vanishes on its
boundary. It is concave and homogeneous of degree one. In particular
\[
 \sum_i f_{\lambda_i}(\lambda)\ge f(1,\ldots,1)>0
\]
by the tangent plane inequality. Thus the structural conditions
(7) and (12)--(14) of \cite{ChuLiLi2024} hold.
By \eqref{upper}, \(v\le a\log|x|+C_*\) for large \(|x|\).
\begin{lemma}  \label{lem:gradient}
Assume \eqref{exact-tail} and $1 \leq k < n$, and let $K \Subset K' \Subset \mathbb{R}^n \setminus \{0\}$
be compact annuli. Let $v$ be a $C^3$ admissible solution of \eqref{equiv-form}.
Then we have
\begin{equation} \label{eq:grad}
 \sup_K |D v_R| \leq C, \qquad v_R(y) = v(Ry),
\end{equation}
for all sufficiently large $R$. The constant $C$ depends on the annuli,
$C_*$, the equation data, and $n, k, \ell$, but not
on $R$.
\end{lemma}

\begin{proof}
Define $\widehat v_R(y) = v(Ry) - a \log R$. By direct calculation we can verify that
\[
 \sigma_k^{1/k} \big( W[\widehat v_R] \big)
       = c_0 e^{2 \widehat v_R} |y|^{-\ell}
\]
on $K'$ for sufficiently large $R$. Also, \eqref{upper} implies a uniform upper
bound for $\widehat v_R$ on $K'$ when $R$ is sufficiently large. By \eqref{eq:converted},
\[
 f \Big( \lambda\big( - A[\widehat v_R] \big) \Big) = (n-2) c_0 |y|^{-\ell}.
\]
The right side has positive infimum and bounded $C^1$ norm on $K'$.
Applied to \(e^{m\widehat v_R}\) on a finite covering by
interior balls, Theorem 1.5 of Chu--Li--Li \cite{ChuLiLi2024} yields a uniform bound for $|D\widehat v_R|$ on $K$. Since
$D\widehat v_R = D v_R$, this proves \eqref{eq:grad}.
\end{proof}

The following Liouville theorem applies to the limiting equation.

\begin{lemma}
\label{lem:liouville}
For $1 \leq k < n$, every continuous viscosity solution of
\[
 \lambda\big( W[v] \big) \in \partial\Gamma_k
       \quad \hbox{in } \mathbb{R}^n\setminus\{0\}
\]
is radial and non-increasing as a function of $|x|$.
\end{lemma}

\begin{proof}
By \eqref{eq:ricci} and \eqref{eq:T}, the equation is equivalent to
$\lambda\big( - A[v] \big) \in \partial{\widetilde\Gamma}_k$.
By Lemma~\ref{lem:cone} and Theorem $1.3^\prime$ of \cite{ChuLiLi2024}, we obtain the radial symmetry
and radial non-increase of $v$.
\end{proof}

\begin{prop}\label{thm:bounded}
Let \(1\le k<n\) and assume \eqref{exact-tail}. Every globally
bounded admissible \(C^3\) solution \(v\) of \eqref{equiv-form} is
radial and has a finite limit \(\beta\) at infinity. In particular
\(e^{mv}=u_{\exp(m\beta)}\).
\end{prop}
\begin{proof}
Set \(v_R(y)=v(Ry)\). On each compact annulus, boundedness and
Lemma~\ref{lem:gradient} give uniform boundedness and equicontinuity.
For all sufficiently large \(R\) on that annulus,
\[
 F(W[v_R])=c_0 R^{2-\ell}e^{2v_R}|y|^{-\ell}\longrightarrow0
\]
uniformly. From any sequence \(R_j\to\infty\) the
Arzel\`a--Ascoli theorem and a diagonal argument give a subsequence
converging locally uniformly on \(\R^n\setminus\{0\}\) to
a continuous \(v_\infty\). The limit satisfies
\(\lambda(W[v_\infty])\in\partial\Gamma_k\) in the viscosity sense.
Indeed, for a test function touching from above, nearby contacts for
\(v_{R_j}\) give a test matrix in \(\overline{\Gamma}_k\) in the limit.
For a test from below an interior point of \(\Gamma_k\) would give
a fixed positive lower bound on \(F(W[v_{R_j}])\) at nearby contacts.
One can make these contacts strict by adding or subtracting a fourth
power of the distance from the contact point.

By Lemma~\ref{lem:liouville} every such limit is radial. Hence
\[
 \sup_{\theta,\omega\in\sph}|v(R\theta)-v(R\omega)|\longrightarrow0,
\]
since otherwise a sequence with oscillation bounded below would
have a subsequence converging uniformly on \(\sph\) to a constant.
Fix an orthogonal map \(O\). The two functions \(v(Ox)\) and \(v(x)\)
solve the same equation. Their difference satisfies
\eqref{linearized-eqn} on each ball. The maximum principle gives
\[
 \sup_{B_R}|v(Ox)-v(x)|\le\osc_{|x|=R}v\longrightarrow0 .
\]
This proves radiality. Integration of \eqref{subharm} now gives
\(v_r>0\) for \(r>0\). The limit \(\beta\) exists by boundedness,
and Theorem~\ref{bounded-existence} identifies the solution.
\end{proof}

\section*{Acknowledgements}
The first author is supported by the National Natural Science Foundation
of China (No. 12571212). The second author is supported by the National Natural Science Foundation
of China  (No. 12141105).

\end{document}